\documentclass[11pt]{amsart}
\usepackage{amsmath, amssymb, eucal, amscd, amstext, verbatim, enumerate, color}
\usepackage{amsmath,amssymb,amsthm}
\usepackage{hyperref}
\usepackage{url}

\usepackage[left=3cm,right=3cm,top=3cm,bottom=3cm]{geometry}
\usepackage{amsmath,amssymb}
\usepackage[varg]{pxfonts}
\usepackage{enumitem}
\usepackage[numbers,sort&compress]{natbib}

\makeatletter
\@namedef{subjclassname@2020}{\textup{2020} Mathematics Subject Classification}
\makeatother

\def\M{\mathcal{M}}
\def\N{\mathcal{N}}
\def\A{\mathcal{A}}
\def\B{\mathcal{B}}
\def\F{\mathcal{F}}

\def\P{\mathcal{P}}

\def\D{\mathcal{D}}
\def\Q{\mathcal{Q}}
\def\R{\mathcal{R}}

\newtheorem{theorem}{Theorem}[section]
\newtheorem{proposition}[theorem]{Proposition}
\newtheorem{lemma}[theorem]{Lemma}

\theoremstyle{remark}
\newtheorem{remark}[theorem]{Remark}
\numberwithin{equation}{section}
\allowdisplaybreaks[4]
\hypersetup{pdftitle={Unique factorization for free products of ultrapowers of type II1 factors},pdfauthor={Zhenquan Wang and Liguang Wang}}

\begin{document}
\title{Unique factorization for free products of ultrapowers of type $\mathrm{II}_1$ factors}
\author[Z. Wang]{Zhenquan Wang}
\address[Z. Wang]{School of Mathematical Sciences, Qufu Normal University, Qufu, Shandong, 273165, China}
\email{wangzhenquan1997@163.com}
\author[L. Wang]{Liguang Wang$^*$}
\address[L. Wang]{School of Mathematical Sciences, Qufu Normal University, Qufu, Shandong, 273165, China}
\email{wangliguang0510@163.com}
\thanks{$^*$ Corresponding author. E-mail: wangliguang0510@163.com}
\thanks{ORCID iDs: \href{https://orcid.org/0009-0009-0976-8466}{https://orcid.org/0009-0009-0976-8466} (Zhenquan Wang), \href{https://orcid.org/0000-0001-6449-7405}{https://orcid.org/0000-0001-6449-7405} (Liguang Wang).}
\date{}

\begin{abstract}
Let $\omega$ be a  nonprincipal ultrafilter on $\mathbb N$.  Let $I$ and $J$ be two finite nonempty sets, $(\N_i)_{i\in I}$ and $(\M_j)_{j\in J}$ be two families of separable type $\mathrm{II}_1$ factors. Set $\M:={\ast}_{j\in J}\M_j^\omega$. If the reduced free products ${\ast}_{i\in I}\N_i^{{\omega}}$ and ${\ast}_{j\in J}\M_j^{{\omega}}$ are isomorphic via $\Theta$, then there exist a bijection $\sigma:I\to J$ and unitaries $u_i\in\mathrm U(\M)$ such that
$$
 u_i\Theta(\N_i^{{\omega}})u_i^{\ast}=\M_{\sigma(i)}^{{\omega}} \qquad(i\in I)
$$
and therefore $\N_i$ and $ \M_{\sigma(i)}$ are elementarily equivalent for every $i\in I$.
\end{abstract}

\maketitle

\section{Introduction}
The uniqueness of free-product decompositions is an important topic in  the  theory of von Neumann algebras. The following isomorphisms of factors
\begin{equation}\label{eq:free-group-example}
 L(\mathbb F_2){\ast}L(\mathbb F_2){\ast}L(\mathbb F_2) \cong L(\mathbb F_6) \cong L(\mathbb F_3){\ast}L(\mathbb F_3)
\end{equation}
show that the number of components can fail to be determined in general, where $\mathbb F_n$ is the free group on $n$ generators. Therefore a uniqueness theorem must need some additional structures of the components.

For separable factors, several rigidity theorems recover this structure from the free product. The first Kurosh-type rigidity result for a free product type $\mathrm{II}_1$ factor was obtained by Ozawa  \cite{q50Ozawa}. In  particular, he showed that if $\R$ is the hyperfinite $\mathrm{II}_1$ factor and $\M=L(\mathbb F_2)\,\overline\otimes\,\R$, then the free products $\M^{{\ast}n}:=\M\ast\M\cdots \ast \M$ of $n$ copies of $\M$ ($n\ge2$) are pairwise non-isomorphic. Ioana--Peterson--Popa \cite{q50IPP} proved Bass--Serre--type uniqueness results for amalgamated free products of weakly rigid factors. Using Popa's deformation/rigidity theory,  Ioana,  Peterson and Popa obtained Kurosh-type rigidity results for tracial free products of weakly rigid type $\mathrm{II}_1$ factors in \cite{q50IPP}. These Kurosh-type rigidity results for $\mathrm{II}_1$ factors were then unified and further generalized by Peterson in \cite{Peterson2009}.  We note that Asher extended Ozawa's original result  to free products of semiexact nonamenable nonprime type $\mathrm{II}_1$ factors with respect to faithful normal states in \cite{Asher}.

Let $I$ be any nonempty set and let $(\M_i, \varphi_i)_{i\in I}$ be any family of nonamenable factors, endowed with arbitrary faithful normal states, such that each $\M_i$ belongs to a large class $\mathcal{C}_{\text{antifree}}$ of (possibly type $\mathrm{III}$) von Neumann algebras including all nonprime factors, all nonfull factors and all factors possessing Cartan subalgebras. Houdayer--Ueda \cite{q50HU} showed that for the free product $(\M, \varphi) = \ast_{i\in I}(\M_i, \varphi_i)$, the free product von Neumann algebra $\M$ retains the cardinality $|I|$ and each nonamenable factor $\M_i$ up to stable inner conjugacy, after permutation of the indices. The main theorem in \cite{q50HU} unifies all previous Kurosh-type rigidity results for free product type $\mathrm{II}_1$ factors and is new for free product type $\mathrm{III}$ factors. They also provide new rigidity phenomena for type $\mathrm{III}$ factors.

Nonseparable components can give rise to a different source of rigidity. Boutonnet--Drimbe--Ioana--Popa \cite[Theorem~1.1]{q50BDIP} proved that, for every diffuse nonseparable abelian  von Neumann algebra $\A$, the  free products ${\A}^{{\ast}n}$  of $n$ copies of $\A$, $2\le n\le\infty$, are pairwise non-isomorphic and have trivial fundamental group when $n<\infty$. Their analysis also shows that a von Neumann subalgebra of a tracial free product ${\B}_1\ast {\B}_2$ with nonseparable relative commutant must intertwine into $\B_1$ or $\B_2$ \cite[Theorem~3.1]{q50BDIP}. The components in this criterion need not be separable.

The  decomposition questions and the  model theory are connected by ultrapowers. Fix a nonprincipal ultrafilter ${\omega}$ on $\mathbb N$, and write ${\M}^{\omega}$ for the tracial ultrapower of a finite factor $\M$. Two finite factors $\N$ and $\M$ are said to be elementarily equivalent, denoted by  $\N\equiv \M$, if they have the same tracial first-order theory. By \L o\'s's theorem,
\begin{equation}\label{eq:los}
 \varphi^{{\M}^{{\omega}}}=\varphi^{\M}
\end{equation}
for every tracial first-order sentence $\varphi$ (\cite{q46FHS}). Consequently, two finite factors are elementarily equivalent  if they have isomorphic tracial ultrapowers (see Farah--Hart--Sherman \cite{q46FHS,FHS3}). Also two separable type $\mathrm{II}_1$ factors that are elementarily equivalent share some common properties such as Property Gamma and the McDuff property \cite{FHS3}. 

Recent work has related these model--theoretic questions to the position of relative commutants in ultrapowers of free products. Houdayer--Ioana \cite{q50HI} proved that, if $\M=\M_1\ast\M_2$ is a tracial free product and $u_i\in \M_i$ are Haar unitaries, meaning that their nonzero powers have trace zero, then $\{u_1\}'\cap \M^{{\omega}}$ and $\{u_2\}'\cap \M^{{\omega}}$ are freely independent. They also constructed a separable type $\mathrm{II}_1$ factor without property Gamma that is not elementarily equivalent to any free product of two diffuse tracial von Neumann algebras.

In 2026, Peterson \cite{q50Peterson} showed a Bass-Serre type strong rigidity result in the setting of ultraproducts to provide an infinite family of pairwise non-elementarily equivalent full factors, each of which embeds into an ultraproduct of the hyperfinite $\mathrm{II}_1$ factor. In particular, if $\P$ is a separable type $\mathrm{II}_1$ factor with property $(T)$ and $\N=\overline{\bigotimes}_{k\in \mathbb N}\P$, then the free powers $\N^{{\ast}r}$ ($r\ge2$) are pairwise non-elementarily equivalent \cite[Theorem~1.4]{q50Peterson}. Theorem~7.15 of \cite{q50Peterson} also  shows that free products need not preserve elementary equivalence.

These results concern free-product factors studied through their ultrapowers. Kunnawalkam Elayavalli \cite{Q3214-Elayavalli} asked a question  about free products of  ultrapowers:  for nonempty finite index sets $I,J$ and separable type $\mathrm{II}_1$ factors $(\N_i)_{i\in I}$ and $(\M_j)_{j\in J}$, does
$$
 {\ast}_{i\in I}\N_i^{{\omega}}\cong {\ast}_{j\in J}\M_j^{{\omega}}
$$
imply that there is a bijection $\sigma:I\to J$ with $\N_i\equiv \M_{\sigma(i)}$ for every $i\in I$? Here each ultrapower is formed before taking the free product.

In this paper we give a positive answer to this question. The following result is our main result which shows that we can  recover the ultrapower components themselves  up to a permutation and unitary conjugacy in the ambient factor.

\begin{theorem}\label{thm:q50-main}
Let $I,J$ be finite nonempty sets, and let $(\N_i)_{i\in I}$ and $(\M_j)_{j\in J}$ be families of separable type $\mathrm{II}_1$ factors. Fix a nonprincipal ultrafilter ${\omega}$ on $\mathbb N$. If
$$
 \Theta:{\ast}_{i\in I}\N_i^{{\omega}}\rightarrow \M:={\ast}_{j\in J}\M_j^{{\omega}}
$$
is an isomorphism, then there are a bijection $\sigma:I\to J$ and unitaries $u_i\in\mathrm U(\M)$ such that
\begin{equation}\label{eq:main-conjugacy}
 u_i\Theta(\N_i^{{\omega}})u_i^{\ast}=\M_{\sigma(i)}^{{\omega}} \qquad(i\in I).
\end{equation}
Consequently, $\N_i^{{\omega}}\cong \M_{\sigma(i)}^{{\omega}}$ and $\N_i\equiv \M_{\sigma(i)}$ for every $i\in I$.
\end{theorem}

The conjugating unitary may depend on the component. In particular, it follows from Theorem~\ref{thm:q50-main} that for every separable type  $\mathrm{II}_1$ factor $\N$, the finite free powers $(\N^{{\omega}})^{{\ast}r}$ (i.e., the free product of $r$ copies of $\N^{{\omega}}$), $r\ge1$, are pairwise non-isomorphic.

The isomorphism
$$
 \bigl(L(\mathbb F_2){\ast}L(\mathbb F_2){\ast}L(\mathbb F_2)\bigr)^{{\omega}} \cong \bigl(L(\mathbb F_3){\ast}L(\mathbb F_3)\bigr)^{{\omega}}
$$
shows that the order of the two operations (taking free products and taking ultrapowers) is essential. Thus isomorphism of ultrapowers of free products can have presentations with different numbers of original components, whereas Theorem~\ref{thm:q50-main} recovers the components of a free product of ultrapowers.

In Section~\ref{sec:definitions}, we recall the construction of  ultrapowers and free products of von Neumann algebras. Popa's intertwining criteria and free-product estimates needed in the proof of our main result are also given. In Section~\ref{sec:localization}, we give the detailed proof of  Theorem~\ref{thm:q50-main} by locating each ultrapower component in a single free component and then matching the two decompositions.

\section{Preliminaries}\label{sec:definitions}

A von Neumann algebra $\M$ is a tracial von Neumann algebra if it has a faithful normal tracial state $\tau$. Let $(\M, \tau)$ be a tracial von Neumann algebra. We use the following notations:
$$
 \|x\|_2=\tau(x^{\ast}x)^{1/2},\qquad \langle x,y\rangle=\tau(y^{\ast}x),\qquad (\M)_1=\{x\in \M:\|x\|\le1\}.
$$
Let $L^2(\M, \tau)$ (also abbreviated as $L^2(\M)$) be the Hilbert space obtained by taking closure of $\M$ under the norm $\|\cdot\|_2$. We denote the unitary group of $\M$ by $\mathrm U(\M)$. For $x, y\in \M$, let  $[x,y]=xy-yx$. We say $\phi:\M_1\rightarrow\M_2$ is an isomorphism between von Neumann algebras $\M_1$ and $\M_2$ if $\phi$ is a bijective unital ${\ast}$-homomorphism. We say a finite von Neumann algebra $(\M, \tau)$ is separable if it has a separable predual. The results in this section allow arbitrary tracial components, with separability assumed only where stated.

Let $(\M, \tau)$ be a tracial von Neumann algebra.  For a von Neumann subalgebra $\B\subset \M$, let $E_{\B}: \M\to \B$ be the unique trace-preserving conditional expectation of $\M$ onto $\B$. $E_{\B}$ is indeed the restriction to $\M$ of the orthogonal projection $e_{\B}$ from $L^2(\M, \tau)$ onto $L^2(\B, \tau|_{\B})$. $E_{\B}$ has  the following bimodularity:
$$
 {E_{\B}}(b_1xb_2)=b_1{E_{\B}}(x)b_2\qquad(b_1,b_2\in \B,\ x\in \M).
$$
For these facts, we refer to  \cite{q08-brown-ozawa}. When $\B\subset q\M q$ with $q\ne0$, let
$$
 {E_{\B}}(x)={E_{\B}}^{q\M q}(qxq)\quad(x\in \M),\qquad \tau_q(x)=\frac{\tau(x)}{\tau(q)}\quad(x\in q\M q).
$$
For projections $p,q$ in a von Neumann algebra $\M$, we say $p$ and $q$ are equivalent, denoted by $p\sim q$, if there exists a partial isometry $v$ such that $v^{\ast}v=p$ and $vv^{\ast}=q$. For $x, y $ in a tracial von Neumann algebra $(\M, \tau)$, we have
\begin{equation}\label{eq:two-norm-products}
 \|xy\|_2\le\|x\|\|y\|_2,\qquad \|xy\|_2\le\|x\|_2\|y\|.
\end{equation}

For a subset $S$ in a von Neumann algebra $\M$, we use $W^{\ast}(S)$ to denote the unital von Neumann subalgebra of $\M$ generated by $S$. 

Every diffuse tracial von Neumann algebra $\M$ contains a Haar unitary $u$. Note that we  have $u^n\to0$ ultraweakly. 

\subsection{Ultrapower}

For a  tracial von Neumann algebra $(\M, \tau)$, let 
$$
\ell^\infty(\mathbb N, \M)=\{(x_n): \sup_{n\in \mathbb N}\|x_n\|<\infty\}
$$  
and 
$$
\mathcal I_{{\omega}}=\{(x_n)\in\ell^\infty(\mathbb N, \M):\lim_{n\to{\omega}}\|x_n\|_2=0\}.
$$
The \textit{tracial ultraproduct} $\M^{\omega} $ is defined as
$$
{\M}^{{\omega}}=\ell^\infty(\mathbb N, \M)/\mathcal I_{{\omega}},
$$
the quotient of $\ell^\infty(\mathbb N, \M) $ by the closed ideal $\mathcal{I}_{\omega}  $. The quotient map is denoted by $\pi$.  We also identify   $\pi((x_n))$ with $(x_n)$ for simplicity. $\M$ admits a natural diagonal inclusion $\iota : \M \to \M^{\omega}$ given by $\iota(x) = (x_n)_{n \in \mathbb N}$ with each $x_n=x$. For notational simplicity we identify $\M$ with $\iota(\M)$.

$\M^{\omega} $ has a trace defined by  $\tau_{{\omega}}((x_n)_{n \in \mathbb N})=\lim_{n\to{\omega}}\tau(x_n)$. The ultrapower of a type $\mathrm{II}_1$ factor is again a $\mathrm{II}_1$ factor; see \cite{GeHadwin,AH, SS}. We first recall the following well-known result (see \cite{Connes1976, SS}).

\begin{lemma}\label{lem:prelim-polar} (\cite{Connes1976, SS})
Let $\M$ be a finite factor. Every unitary $u\in\M^\omega$ has representatives $u_n\in\mathrm U(\M)$ such that $u=(u_n)_{{n \in \mathbb N}} $.
\end{lemma}

We next establish the relative-commutant property of ultrapowers used in the localization argument.

\begin{lemma}\label{lem:q50-nonseparable-centralizer}
Let $\M$ be a type $\mathrm{II}_1$ factor and let $\A\subset {\M}^{{\omega}}$ be a separable diffuse abelian unital von Neumann subalgebra. Then $\A'\cap {\M}^{{\omega}}$ is nonseparable.
\end{lemma}

\begin{proof}{ 
Suppose that $\P=\A'\cap {\M}^{{\omega}}$ is separable. Choose $2$-norm dense sequences $\{c_j: j\in \mathbb N\}$ and $\{y_j: j\in \mathbb N\} $ of  $(\A)_1$ and $(\P)_1$, respectively. Let $u\in \A$ be a Haar unitary. Its powers are orthonormal in $L^2({\M}^{{\omega}})$, so Bessel's inequality gives
$$
 \sum_{m\ge1}|\tau_{{\omega}}(y_j^{\ast}u^m)|^2\le\|y_j\|_2^2.
$$
Thus each coefficient tends to zero as $m\to\infty$. For each $k\ge1$, choose one $m_k\ge1$ such that
$$
 |\tau_{{\omega}}(y_j^{\ast}u^{m_k})|<1/(2k)\qquad(1\le j\le k).
$$
Also $[u^{m_k},c_j]=0$ for every $j,k$, since $\A$ is abelian.

By Lemma~\ref{lem:prelim-polar}, there exist unitaries $\{u_n: n\in \mathbb N\}$ in $\M$ such that $ u=(u_n)$.  We may assume that  $c_j =(c_{j,n})$, $y_j =(y_{j,n})$  with $c_{j, n}, \ y_{j, n}\in \M$.  For fixed $k$, the preceding relations imply that
$$
 S_k=\left\{n: \max_{1\le j\le k} \max\left\{\|[u_n^{m_k},c_{j,n}]\|_2, |\tau(y_{j,n}^{\ast}u_n^{m_k})|\right\}<1/k \right\}\in{\omega}.
$$
Define the nested sets and finite integers
$$
 A_k=\{n:n\ge k\}\cap\bigcap_{\ell=1}^kS_\ell,\qquad k(n)=\max\bigl(\{k:n\in A_k\}\cup\{0\}\bigr).
$$
Every $A_k$ belongs to ${\omega}$. The bound $k(n)\le n$ makes the maximum finite, and $A_L\subset\{n:k(n)\ge L\}$ gives $k(n)\to_{{\omega}}\infty$. Set
$$
 v_n=\begin{cases}u_n^{m_{k(n)}},&k(n)\ge1,\\1,&k(n)=0,\end{cases}
 \qquad v=(v_n).
$$
Each $v_n$ is unitary, so $v=(v_n)$ is a   unitary. If $k(n)\ge j$, then $n\in A_{k(n)}\subset S_{k(n)}$, and hence
$$
 \|[v_n,c_{j,n}]\|_2<1/k(n),\qquad |\tau(y_{j,n}^{\ast}v_n)|<1/k(n).
$$
For fixed $j$, these bounds hold on a set in ${\omega}$ and their right sides tend to zero. Letting $n\rightarrow \omega$ gives  $[v,c_j]=0$ and $\tau_{{\omega}}(y_j^{\ast}v)=0$.

For any $c\in (\A)_1$, we have
$$
 \|[v,c]\|_2\le2\|c-c_j\|_2+\|[v,c_j]\|_2=2\|c-c_j\|_2.
$$
Approximating $c$ by a subsequence $\{c_{j_r}\}_{r\in \mathbb N}$, we have $[v, c]=0$. Thus $v\in (\P)_1$. On the other hand, for every $j$, we have
$$
 \|v-y_j\|_2^2 =1+\|y_j\|_2^2-2\operatorname{Re}\tau_{{\omega}}(y_j^{\ast}v) =1+\|y_j\|_2^2\ge1
$$
and this contradicts the density of $(y_j)$ in $(\P)_1$. This completes the proof.}
\end{proof}

\subsection{Reduced free products}\label{sec:free-product-estimates}

Now we recall the construction of reduced free products of finite von Neumann algebras. Given a nonempty finite family of tracial von Neumann algebras $(\B_i,\tau_i)_{i\in I}$.  Let $\M={\ast}_{i\in I}\B_i$ be their reduced free product (see \cite{VDN}). For each $i\in I$, let $\B_i^\circ=\{b\in \B_i:\tau_i(b)=0\}$. A  reduced word of $\M$ is a word of the form $x = x_{i_1}x_{i_2}\dots x_{i_n}$, with $x_{i_k} \in \B_{i_k}^{\circ}$, $i_k \in I$, $i_r\ne i_{r+1}$, $1\le r<n$. Note $\M$ has a dense $\ast$-subalgebra
\begin{equation}
\mathbb{C}1 \oplus \bigoplus_{n \ge 1} \bigoplus_{\substack{i_j \in I \\ i_r\ne i_{r+1}, 1\le r<n}} \operatorname{sp}\B_{i_1} ^{\circ}\B_{i_2}^{\circ} \dots \B_{i_n} ^{\circ}
\end{equation}  with the trace $\tau = {\ast}_{i\in I} \tau_i$ defined by $\tau(x) = 0$ for reduced words $x = x_{i_1}x_{i_2}\dots x_{i_n}$, with $x_{i_k} \in \B_{i_k}^{\circ}$, $i_k \in I$, $i_r\ne i_{r+1}$, $1\le r<n$. Denote  $L^2(\B_i)^\circ=L^2(\B_i)\ominus\mathbb C1$. Then we have 
\begin{equation}\label{eq:free-product-space}
 L^2(\M)\cong \mathbb C1\oplus
 \bigoplus_{\substack{k\ge1,\ i_1,\ldots,i_k\in I\\ i_r\ne i_{r+1},1\le r<k}}
 L^2(\B_{i_1})^\circ\otimes\cdots\otimes L^2(\B_{i_k})^\circ.
\end{equation}
For each $i\in I$, the conditional expectation $E_{\B_i}$ from $\M$ onto $\B_i$ annihilates every reduced word containing a letter from $\B_j$ with $j\neq i$. It is known that the free product is associative and $L(G{\ast}H)\cong L(G){\ast}L(H)$  for discrete groups $G$ and $H$ (see \cite{VDN}). Also the free product of a finite number of type  $\mathrm{II}_1$ factors is again a type  $\mathrm{II}_1$ factor \cite{VDN,Ueda}.

We also record the free-component properties needed to turn containments into equalities. The resulting normalizer statements are standard; see \cite[Theorem~7.5.1]{q50BrownSymbiosis}. 

\begin{lemma}\label{lem:q50-mixing}   
Let $\{(\B_i, \tau_i): i\in I\}$ be a finite family of tracial von Neumann algebras. Let $\M=\ast_{i\in I}\B_i$ be the reduced free product. Fix $i\in I$, and let $(a_n)$ be a sequence of contractions in $\B_i$ that converges weakly to zero. Then
\begin{enumerate}
\item $\|E_{\B_i}(xa_ny)\|_2\to0$ for all $x,y\in\M$ with $E_{\B_i}(x)=E_{\B_i}(y)=0$;
\item $\|E_{\B_j}(xa_ny)\|_2\to0$ for all $x,y\in \M$ and $j\ne i$.
\end{enumerate}
\end{lemma}

\begin{proof} {
For part~(1) write $j=i$; for part~(2) fix $j\ne i$. First take $x,y$ to be reduced words, allowing the empty word in part~(2). Write $x=x'c$, where $c$ is its last letter if that letter belongs to $\B_i$, and $c=1$ otherwise. Similarly, write $y=dy'$, removing its first letter only when that letter belongs to $\B_i$. Thus a nonempty $x'$ ends outside $\B_i$, and a nonempty $y'$ begins outside $\B_i$.

Set $t_n=ca_nd-\tau(ca_nd)1\in \B_i^\circ$. Then
$$
 xa_ny=x't_ny'+\tau(ca_nd)x'y'.
$$
The first term, unless zero, is a  reduced word. In part~(1), each of $x,y$ contains a letter outside $\B_i$, because its expectation onto $\B_i$ is zero. These letters remain in $x',y'$, so $E_{\B_i}(x't_ny')=0$. In part~(2), the letter $t_n\in \B_i^\circ$ lies outside $\B_j$, so $E_{\B_j}(x't_ny')=0$. In both cases,
$$
 \|E_{\B_j}(xa_ny)\|_2=|\tau(ca_nd)| \cdot \|E_{\B_j}(x'y')\|_2\rightarrow0
$$
since $a\mapsto\tau(cad)$ is a normal functional and $(a_n)$ converges weakly to zero. By linearity, the results hold true for  finite linear combinations of reduced words.

For arbitrary $x,y\in \M$ and $\varepsilon>0$,  choose a finite linear combination $x_0$  of reduced words with $\|x-x_0\|_2<\varepsilon/(1+\|y\|)$, and a finite linear combination $y_0$  of reduced words with $\|y-y_0\|_2<\varepsilon/(1+\|x_0\|)$. In case~(1), we can choose $x_0, y_0$ in $\ker E_{\B_i}$: applying $1-E_{\B_i}$ preserves finite linear combinations of reduced words and does not increase their $2$-norm errors. Contractivity and \eqref{eq:two-norm-products} give
$$
 \begin{aligned}
 \|E_{\B_j}(xa_ny)\|_2
 &\le\|x-x_0\|_2\|y\|
      +\|E_{\B_j}(x_0a_ny_0)\|_2
      +\|x_0\|\|y-y_0\|_2\\
 &<2\varepsilon+\|E_{\B_j}(x_0a_ny_0)\|_2.
 \end{aligned}
$$
The term  $\|E_{\B_j}(x_0a_ny_0)\|_2$ tends to zero by the argument above. Letting $\varepsilon\downarrow0$ finishes the proof.}
\end{proof}

\begin{lemma}\label{lem:q50-no-one-sided} Let $I$ be a nonempty finite set and $ \B_i$ be a type $\mathrm{II}_1$ factor for each $i\in I$.
Let $\M={\ast}_{i\in I}\B_i$. Then we have the following results.
\begin{enumerate}
\item $\B_i'\cap \M=\mathbb C1$ for each $i\in I$;
\item When $i\ne j$, no unitary $u\in \mathrm U(\M)$ satisfies $u\B_i u^{\ast}\subset\B_j$;
\item If $u\in \mathrm U(\M)$ satisfies $u\B_iu^{\ast}\subset \B_i$, then $u\in \B_i$ and $u\B_iu^{\ast}=\B_i$.
\end{enumerate}
\end{lemma} 

\begin{proof}
In each case, we always choose a Haar unitary $w\in \B_i$ and put $a_n=w^n$. Then $a_n$  converges weakly to zero. 

(1) Take $x\in\B_i'\cap\M$ and put $z=x-E_{\B_i}(x)$. Bimodularity of conditional expectations implies that $E_{\B_i}(x)$  commutes with $\B_i$ and hence $z$ also commutes with $\B_i$. Note we have $E_{\B_i}(z)=0$. Thus $ \|E_{\B_i}(za_nz^{\ast})\|_2\rightarrow0$ by Lemma~\ref{lem:q50-mixing}(1). Since $ E_{\B_i}(za_nz^{\ast})=a_nE_{\B_i}(zz^{\ast})$, we have  $\|a_nE_{\B_i}(zz^{\ast})\|_2\rightarrow 0.$  Since  $a_n$ is a  unitary, we have $E_{\B_i}(zz^{\ast})=0$. Taking traces gives $\|z\|_2^2=\tau(E_{\B_i}(zz^{\ast}))=0$. Hence $z=0$ and  $x=E_{\B_i}(x)\in \B_i$. Then $x\in \mathbb{C}1$ since  $\B_i$ is a  factor.

(2) If there is a unitary $u\in\mathrm U(\M)$ such that $u\B_iu^{\ast}\subset \B_j$ with $j\ne i$, then $ua_nu^{\ast}\in \B_j$ is unitary.   Lemma~\ref{lem:q50-mixing}(2) implies $  \|E_{\B_j}(ua_nu^{\ast})\|_2\rightarrow0.$ Since $E_{\B_j}(ua_nu^{\ast})=ua_nu^{\ast}$ is a unitary, we have  $\|ua_nu^{\ast}\|_2=1$ and this is a contradiction.

(3) Write $b=E_{\B_i}(u)$ and $z=u-b$. Since $E_{\B_i}(z)=E_{\B_i}(z^{\ast})=0$, bimodularity gives
$$
 E_{\B_i}(ba_nz^{\ast})=ba_nE_{\B_i}(z^{\ast})=0
$$
and similarly $ E_{\B_i}(za_nb^{\ast})=0.$ It follows from Lemma~\ref{lem:q50-mixing}(1) that  $\|E_{\B_i}(za_nz^{\ast})\|_2\rightarrow 0.$ The containment $u\B_iu^{\ast}\subset \B_i$ implies $ ua_nu^{\ast}\in \B_i$. Since
$$
 ua_nu^{\ast}=ba_nb^{\ast}+E_{\B_i}(za_nz^{\ast}),
$$
 we have
$$
 1=\lim_n\|ba_nb^{\ast}\|_2 \le\|b\|\|b\|_2\le\|b\|_2\le\|u\|_2=1.
$$
Thus $\|b\|_2=1$. Orthogonality of $E_{\B_i}$ gives $\|u-b\|_2^2=1-\|b\|_2^2=0$ and hence $u=b\in \B_i$. Therefore we also have $u\B_iu^{\ast}=\B_i$. This completes the proof.
\end{proof}

\subsection{Intertwining by bimodules}\label{sec:intertwining-criteria}

In the early 2000s, S. Popa introduced in \cite[Theorem 2.1 and Corollary 2.3]{Popa20061} the following powerful criterion for the existence of intertwiners between arbitrary subalgebras of tracial von Neumann algebras. Let $p,q\in \M$ be nonzero projections in a tracial von Neumann algebra $\M$, and let $\A\subset p \M p$ and $\B\subset q\M q$ be two von Neumann subalgebras with units $p$ and $q$ respectively.
\begin{theorem}\label{thm:Popa20261} (\cite{q50BDIP})
 Let $(\M, \tau)$ be a tracial von Neumann algebra and $\A \subset p\M p, \B \subset q\M q$ be von Neumann subalgebras. Then the following conditions are equivalent.
\begin{enumerate}
    \item[(1)]  There exist nonzero projections $p_0 \in \A, q_0 \in \B$, a normal unital $\ast$-homomorphism $\theta: p_0\A p_0 \to q_0 \B q_0$ and a nonzero partial isometry $v \in q_0 \M p_0$ such that
    \begin{equation}\label{eq:intertwiner}
    \theta(x)v = vx
    \end{equation}  for all $x \in p_0\A p_0$.
    \item[(2)]  There is no net $u_n \in \mathrm U(\A)$ satisfying $\|E_{\B}(x^\ast u_ny)\|_2 \to 0$, for all $x, y \in p \M q$.
\end{enumerate}
\end{theorem}

If (1) or (2) of Theorem \ref{thm:Popa20261} holds true, we write $\A \prec_{\M} \B$ and say that \textit{a corner of $\A$ embeds into $\B$ inside $\M$}.  It follows from \eqref{eq:intertwiner} that 
\begin{equation}\label{eq:supports}
 v^{\ast}v\in(p_0 \A p_0)'\cap p_0 \M p_0,\qquad vv^{\ast}\in\theta(p_0\A p_0)'\cap q_0\M q_0.
\end{equation}
 
It follows from \cite{PopaHT} that $\A\nprec_{\M} \B$ if and only if, for every finite $F\subset \M\times \M$ and every $\varepsilon>0$, there is $u\in\mathrm U(\A)$ such that
\begin{equation}\label{eq:finite-tests}
 \|{E_{\B}}(xuy)\|_2<\varepsilon\qquad((x,y)\in F).
\end{equation}
 
Let $\B_1, \B_2$ be tracial von Neumann algebras and $\M=\B_1{\ast}\B_2$. By \cite{PV10},  given $\rho \in (0,1)$, we have a unital tracial completely positive map $m_\rho : \M \to \M$ such that $m_\rho(x_1x_2 \cdots x_n) = \rho^n x_1x_2 \cdots x_n$, for every $n \in \mathbb N$ and $x_j \in \B_{i_j} \ominus \mathbb{C}1$, where $i_j \in \{1, 2\}$, for every $1 \le j \le n$, and $i_j \neq i_{j+1}$, for every $1 \le j \le n-1$. Note that $\lim_{\rho \to 1} \|m_\rho(x) - x\|_2 = 0$ and the map $(0,1) \ni \rho \mapsto \|m_\rho(x)\|_2$ is increasing, i.e., for every $x \in \M$,
\begin{equation}\label{eq:multiplier-monotone}
 \|m_\rho(x)\|_2\le\|m_{\rho'}(x)\|_2 \qquad(0<\rho\le\rho'<1).
\end{equation}

We also use the following results of Boutonnet--Drimbe--Ioana--Popa \cite[Theorems~3.1 and~3.2]{q50BDIP}. The word-length criterion in part~(2) is attributed  to Ioana--Peterson--Popa \cite{q50IPP}. We remark that the components $\B_1$ and $\B_2$ may be nonseparable.

\begin{theorem}\label{thm:external} (\cite{q50BDIP})
Let $\B_1,\B_2$ be tracial von Neumann algebras and  $\M=\B_1{\ast}\B_2$. Let $p\in \M$ be a nonzero projection. Suppose $\A\subset p\M p$ is a von Neumann subalgebra.
\begin{enumerate}
\item If $\A'\cap p\M p$ is nonseparable, then $\A\prec_{\M}\B_1$ or $\A\prec_{\M} \B_2$.
\item We have $\A\prec_{\M}\B_1$ or $\A\prec_{\M} \B_2$ if and only if
$$
 \inf_{u\in\mathrm U(\A)}\|m_\rho(u)\|_2>0
$$
for some $\rho\in(0,1)$.
\end{enumerate}
\end{theorem}

\section{Proof of the main result}\label{sec:localization}

\subsection{Intertwining into a free component}\label{sec:intertwining-localization}

The abelian reduction below is a special case of \cite[Corollary~7.2.3]{q50BrownSymbiosis}; see also \cite[Appendix~F]{q08-brown-ozawa}. We give the construction with a common identity, as required for the subsequent ultrapower argument.

\begin{lemma}\label{lem:q50-abelian-witness}
Let $\D$ be a separable tracial von Neumann algebra and let $\Q, \D_1, \D_2\subset \D$ be unital von Neumann subalgebras. If $\Q\nprec_{\D}\D_i$ for $i=1,2$, then there is a separable diffuse abelian unital subalgebra $\A\subset \Q$ such that $\A\nprec_{\D}\D_i$ for $i=1,2$.
\end{lemma}

\begin{proof}
First, we show that $\Q$ is diffuse. Otherwise, there exists a minimal projection $e\in \Q$ such that $e\Q e=\mathbb Ce$. Consider the homomorphism $\theta(\lambda e)=\lambda1$ and partial isometry $v=e$, we have $\Q\prec_{\D}\D_i$ for $i=1, 2$. This is a contradiction.

Next we claim that if $\P\subset \Q$ is a finite dimensional abelian unital von Neumann subalgebra, then $\P'\cap \Q\nprec_{\D}\D_i$. Let $p_1,\ldots,p_s$ be the atoms of $\P$ with $\sum_{j=1}^{s}p_j=1$. Then
$$
 \N:=\P'\cap \Q=\bigoplus_{j=1}^s p_j \Q p_j.
$$
Suppose there exists an $i\in \{1, 2\}$ such that $\N\prec_{\D}\D_i$. Then there exist projections $e\in\N$, $f\in\D_i$, a $\ast$-homomorphism $\theta:e\N e\to f\D_i f$, and a partial isometry $0\ne v\in f\D e$ as in \eqref{eq:intertwiner}, i.e., $\theta(x)v = vx$ for all $x\in e\N e$. For $j=1, \cdots, s$, let $e_j=ep_j$. Then $e=\sum_{j=1}^{s}e_j$.  Since each $p_j$ is a central projection in $\N$,  each $e_j$ is also a central projection in $e\N e$. As $ve=v\ne0$, there exists a $j_0$ with $v_{j_0}:=ve_{j_0}\ne0$. The support identity \eqref{eq:supports} gives $[v^{\ast}v, e_{j_0}]=0$, so $v_{j_0}^{\ast}v_{j_0}=e_{j_0}v^{\ast}v$ is a projection. Thus $v_{j_0}$ is a partial isometry. Put $f_{j_0}=\theta(e_{j_0})\in \D_i$. Then $f_{j_0}v_{j_0}=v_{j_0}=v_{j_0}e_{j_0}$, so $f_{j_0}\ne0$. Since $e_{j_0}\Q e_{j_0}=e_{j_0}\N e_{j_0}$, the restriction $\theta|_{e_{j_0}\Q e_{j_0}}:e_{j_0}\Q e_{j_0}\to f_{j_0}\D_if_{j_0}$ is unital with respect to the corner identities and satisfies
$$
 \theta(x)v_{j_0}=v_{j_0}x\qquad(x\in e_{j_0}\Q e_{j_0}).
$$
Together with $v_{j_0}\in f_{j_0}\D e_{j_0}$, we have  $\Q\prec_{\D}\D_i$. This is a contradiction and  proves  the claim.

Choose a $2$-norm dense sequence $(z_n)$ in the unit ball of $\D$. Starting with $\A_0=\mathbb C1$, we construct increasing finite-dimensional abelian von Neumann algebras $\A_n\subset \Q$. At stage $n$, refine each atom of $\A_{n-1}$ into finitely many subprojections of trace at most $2^{-n}$, and let $\F_0$ be their span. This is possible because $\Q$ is diffuse. It gives $\A_{n-1}\subset \F_0\subset \Q$.

By the claim, $\F_0'\cap\Q\nprec_{\D}\D_1$. Apply \eqref{eq:finite-tests} to choose $u_{n,1}\in\mathrm U(\F_0'\cap\Q)$ with $$\|E_{\D_1}(z_k u_{n,1}z_l)\|_2<\frac{1}{2n}$$ for $1\le k,l\le n$. Choose a finite-spectrum unitary $w_{n,1}\in W^{\ast}(u_{n,1})$ with $\|w_{n,1}-u_{n,1}\|<\frac{1}{2n}$. Then $\F_1=W^{\ast}(\F_0,w_{n,1})$ is an abelian finite dimensional von Neumann algebra.

Applying the claim to $\F_1$, we have also $\F_1'\cap\Q\nprec_{\D}\D_2$. In the same way, choose $u_{n,2}\in\mathrm U(\F_1'\cap\Q)$ with $$\|E_{\D_2}(z_k u_{n,2}z_l)\|_2<\frac{1}{2n}$$ for $1\le k,l\le n$, and a finite-spectrum unitary $w_{n,2}\in W^{\ast}(u_{n,2})$ with $\|w_{n,2}-u_{n,2}\|<\frac{1}{2n}$. Since $w_{n,2}$ commutes with $\F_1$, the algebra $\A_n=\F_2=W^{\ast}(\F_1,w_{n,2})$ is finite dimensional and abelian. Its atoms refine those of $\F_0$ and have trace at most $2^{-n}$.

Since $\|z_k\|,\|z_l\|\le1$, for $i=1,2$ and $1\le k,l\le n$, contractivity gives
\begin{equation}\label{eq:abelian-tests}
 \|E_{\D_i}(z_k w_{n,i}z_l)\|_2\le\|E_{\D_i}(z_k u_{n,i}z_l)\|_2+\|w_{n,i}-u_{n,i}\|<1/n.
 \end{equation} 

The algebra $\A=W^{\ast}(\bigcup_n \A_n)$ is a separable, abelian, and unital von Neumann algebra. If $r\in \A$ is  a nonzero minimal projection, then its products with the atoms of $\A_n$ would partition $r$. Exactly one would equal $r$, giving $0<\tau(r)\le2^{-n}$ for every $n$, a contradiction. Thus $\A$ is diffuse.

Fix $i\in\{1,2\}$. For contractions $x,y\in \D$, $\forall \varepsilon>0$, choose $k, l$ such that $\|x-z_k\|_2<\frac{\varepsilon}{3},  \|y-z_l\|_2<\frac{\varepsilon}{3}$. Choose $N\ge\max\{k,l\}$ such that $\forall n\ge N,\ \frac1n<\frac{\varepsilon}{3}$. Then \eqref{eq:abelian-tests} gives
$$
 \|E_{\D_i}(xw_{n,i}y)\|_2 \le\|x-z_k\|_2+1/n+\|y-z_l\|_2\leq \frac{2\varepsilon}{3} +\frac{1}{n}< \varepsilon. 
$$
Hence $ \|E_{\D_i}(xw_{n,i}y)\|_2 $ converges to zero for all $x,y\in \D$. Since $w_{n,i}\in\mathrm U(\A)$, we have $\A\nprec_{\D}\D_i$ for $i=1, 2$. This completes the proof. 
\end{proof}

The next proposition is related to the embedding of an ultrapower into free products of  tracial von Neumann algebras.

\begin{proposition}\label{prop:q50-intertwine-localization}
Let $\B_1$ and $\B_2$ be type $\mathrm{II}_1$ factors and  $\M=\B_1{\ast}\B_2$. Let $\P\subset\M$ be a unital subfactor isomorphic to $\N^\omega$ for some type $\mathrm{II}_1$ factor $\N$. Then $\P\prec_{\M}\B_1$ or $\P\prec_{\M}\B_2$.
\end{proposition}

\begin{proof}
Suppose that $\P\nprec_{\M}\B_i$ for $i=1,2$.  We first carry out the separable reductions as in \cite[Corollary~3.3 and Lemma~3.4]{q50BDIP}. Put $\rho_n=1-1/(n+1)$. By Theorem~\ref{thm:external}(2), choose $u_n\in\mathrm U(\P)$ such that  $\|m_{\rho_n}^{\M}(u_n)\|_2<1/n$, and set $\Q=W^{\ast}(u_n:n\ge1)$. This is a separable unital von Neumann subalgebra of $\P$. For fixed $\rho\in(0,1)$, there exists \(N_\rho\) such that $\rho\le\rho_n$ for every $n\ge N_\rho$, therefore \eqref{eq:multiplier-monotone} gives
$$
 \|m_\rho^{\M}(u_n)\|_2\le\|m_{\rho_n}^{\M}(u_n)\|_2<1/n \qquad (n\ge N_\rho).
$$
Consequently, the infimum over $\mathrm U(\Q)$ is zero for every $\rho$, and Theorem~\ref{thm:external}(2) yields $\Q\nprec_{\M}\B_i$ for both $i$.

We want to place $\Q$ in a separable ambient free product. For every $n,m\ge1$, there is a finite linear combination $s_{n,m}$ of $1$ and reduced words in $\M$ such that $\|u_n-s_{n,m}\|_2<2^{-m}$. For $i=1,2$, let $\D_i\subset \B_i$ be generated by all the letters from $\B_i$ appearing in these countably many sums. Each $\D_i$ is separable and unital with trace $\tau_{i}|_{\D_i}$. The two algebras are free inside $\M$  and they  generate a von Neumann algebra
$$
 \D=\D_1{\ast}\D_2\subset \M.
$$
Every $s_{n,m}$ belongs to $\D$. Since $E_{\D}$ is the conditional expectation of $\M$ onto $\D$, we have
$$
 \|u_n-E_{\D}(u_n)\|_2 \le\|u_n-s_{n,m}\|_2+\|E_{\D}(s_{n,m}-u_n)\|_2 <2^{1-m}.
$$
Letting $m\to\infty$ gives $u_n\in \D$ and hence $\Q\subset \D$. If $\Q\prec_{\D}\D_i$, then a corner of $\Q$ embeds into  a corner of $\D_i$ and therefore $\Q\prec_{\M}\B_i$. This is a contradiction.  Hence we have $\Q\nprec_{\D}\D_i$ for $i=1,2$.

Since $\D$ is separable, it follows from  Lemma~\ref{lem:q50-abelian-witness} that there exists a separable diffuse abelian unital von Neumann subalgebra $\A\subset \Q$ such that $\A\nprec_{\D}\D_i$ for $i=1,2$. We must also establish failure of intertwining in the larger algebra $\M$. For  reduced words from $\D$, their lengths and traces in $\D_1{\ast}\D_2$ and $\B_1{\ast}\B_2$ are  same. Thus $m_\rho^{\M}$ and $m_\rho^{\D}$ agree on $\D$. It follows from Theorem~\ref{thm:external}(2) that 
$$
 \inf_{u\in\mathrm U(\A)}\|m_\rho^{\M}(u)\|_2 =\inf_{u\in\mathrm U(\A)}\|m_\rho^{\D}(u)\|_2=0 \qquad(0<\rho<1).
$$
Again this implies that $\A\nprec_{\M}\B_i$ for each $i$.

Finally, since $\A\subset\P$ with $\P\cong\N^\omega$, it follows from Lemma~\ref{lem:q50-nonseparable-centralizer}  that $\A'\cap \P$ is nonseparable. Since $(\A'\cap \P)_1\subset (\A'\cap \M)_1$  we have that $\A'\cap \M$ is nonseparable. It follows from Theorem~\ref{thm:external}(1) that  $\A\prec_{\M}\B_i$ for some $i$. This is a contradiction and completes the proof.
\end{proof}

\subsection{From intertwining to unitary containment}\label{sec:unitary-containment}

An inclusion $\P\subset \M$ of von Neumann algebras is irreducible if $\P'\cap {\M}=\mathbb C1$. {  Under this assumption, the intertwiner supplied by Proposition~\ref{prop:q50-intertwine-localization} has full initial support on its corner. We then show that its final support belongs to the target component and extend the corner inclusion to a unitary containment of $\P$. Once intertwining is known, the unitary-containment conclusion is the irreducible case of \cite[Theorem~7.5.2]{q50BrownSymbiosis}. We give a direct proof to track the support projections explicitly.}

\begin{lemma}\label{lem:q50-irreducible-corner}
Let $\P\subset\M$ be an inclusion of finite factors with $\P'\cap \M=\mathbb C1$. Then $(p\P p)'\cap p\M p=\mathbb Cp$ for every nonzero projection $p\in \P$.
\end{lemma}

This result is well-known and we include a proof for completeness.

\begin{proof}{ 
Let $x\in(p\P p)'\cap p\M p$. Partition $1-p$ into finitely many orthogonal projections $e_1,\ldots,e_s\in \P$ with traces at most $\tau(p)$. For each $j$, projection comparison in $\P$ gives a projection $r_j\in \P$ with $r_j\le p$ and $\tau(r_j)=\tau(e_j)$, and a partial isometry $a_j\in \P$ with $a_j^{\ast}a_j=r_j$ and $a_ja_j^{\ast}=e_j$. Add $a_0=e_0=p$. The ranges $(e_j)_{j=0}^s$ partition $1$, while the initial projections need not be orthogonal. If $p=1$, only $a_0$ is needed.

Set $y=\sum_{j=0}^s a_jxa_j^{\ast}$. For $b\in \P$, the elements $a_i^{\ast}ba_j$ belong to $p\P p$. Orthogonality of the range projections and commutation of $x$ with the initial projections give
$$
 e_i(yb-by)e_j=a_i[x,a_i^{\ast}ba_j]a_j^{\ast}=0.
$$
Since the $e_j$ sum to $1$, all these block identities imply $yb=by$. Thus $y\in \P'\cap\M=\mathbb C1$. Also $pyp=x$, because $a_0=p$ and the other ranges are orthogonal to $p$. It follows that $x\in\mathbb Cp$.}
\end{proof}

\begin{proposition}\label{prop:q50-unitary-localization}
Suppose  $\B_1$ and $ \B_2$ are two type $\mathrm{II}_1$ factors. Let $\M=\B_1{\ast}\B_2$ and  $\P\subset \M$  be a unital subfactor isomorphic to $\N^{{\omega}}$ for some type $\mathrm{II}_1$ factor $\N$. If $\P'\cap \M=\mathbb C1$, then there exist an $i\in\{1,2\}$ and a unitary  $u\in\mathrm U(\M)$ such that $u\P u^{\ast}\subset \B_i$.
\end{proposition}

\begin{proof}
By Proposition~\ref{prop:q50-intertwine-localization}, choose $i\in\{1, 2\}$ with $\P\prec_{\M} \B_i$. Then there exist  nonzero projections $p\in \P$ and $f\in \B_i$, a normal unital $\ast$-homomorphism $\theta:p\P p\to f \B_i f$, and a nonzero partial isometry $v\in f\M p$ such that $\theta(a)v=va$ for $a\in p\P p$. By \eqref{eq:supports} and Lemma~\ref{lem:q50-irreducible-corner},
$$
 0\ne v^{\ast}v\in(p\P p)'\cap p\M p=\mathbb Cp.
$$
As $v^{\ast}v$ is a nonzero projection, $v^{\ast}v=p$. Put $q=vv^{\ast}\le f$. Then $q$ commutes with $\A=\theta(p\P p)$. The homomorphism $\theta$ is injective: its kernel is a weakly closed ideal in the factor $p\P p$, and it cannot be the whole factor because $\theta(p)v=v\ne0$. Hence $\A$ is a diffuse factor with identity $f$.

We first prove that $q\in \B_i$. Set $E=E_{\B_i}$ and $z=q-E(q)$. Then $E(z)=0$ and $z=fzf$. For $a\in \A$, since $q$ commutes with $\A$, we have
$$
 aE(q)=E(aq)=E(qa)=E(q)a
$$
and therefore  $z$ commutes with $\A$. Choose a Haar unitary $w\in \A$ (with respect to the normalized trace $\tau_f$). The sequence $\{w^n:n\in \mathbb N\} $ is supported on  $f$ and converges to $0$ weakly. Lemma~\ref{lem:q50-mixing}(1) therefore gives
$$
 \|E(zw^nz^{\ast})\|_2\rightarrow 0.
$$
Note we have $ E(zw^nz^{\ast})=w^nE(zz^{\ast}) $. Let $d=E(zz^{\ast})\in f \B_if$. Since $(w^n)^{\ast}w^n=f$,
$$
 \|w^nd\|_2^2=\tau(d^{\ast}fd)=\|d\|_2^2.
$$
The preceding convergence forces $d=0$, and then $\|z\|_2^2=\tau(zz^{\ast})=\tau(d)=0$. Thus $q=E(q)\in \B_i$.

For $a\in p\P p$, the intertwining relation now gives
\begin{equation}\label{eq:corner-containment}
 vav^{\ast}=\theta(a)q\in q \B_iq,\qquad \tau(q)=\tau(vv^{\ast})=\tau(v^{\ast}v)=\tau(p).
\end{equation}
Because $v^{\ast}v=p$ and $vv^{\ast}=q$, conjugation by $v$ is a unital injective ${\ast}$-homomorphism from $p\P p$ into $q \B_iq$. It preserves the normalized corner traces:
$$
 \tau_q(vav^{\ast}) =\frac{\tau(av^{\ast}v)}{\tau(q)} =\frac{\tau(a)}{\tau(p)}=\tau_p(a).
$$

To extend this corner inclusion to the whole factor, choose an integer $k\ge1$ with $1/k\le\tau(p)$ and a projection $p_0\le p$ in $\P$ with $\tau(p_0)=1/k$. Put $v_0=vp_0$ and $q_0=v_0v_0^{\ast}$. Equation \eqref{eq:corner-containment} implies
$$
 v_0^{\ast}v_0=p_0,\qquad q_0=vp_0v^{\ast}=\theta(p_0)q\in \B_i,\qquad \tau(q_0)=1/k.
$$
Since $\theta(p_0)$ and $q$ commute, $\theta(p_0)q$ is a projection and $v_0(p_0\P p_0)v_0^{\ast}\subset q_0\B_i q_0$.

Partition the identity in $\P$ into orthogonal equivalent projections $p_1,\ldots,p_k$ with trace $1/k$, and the identity in $\B_i$ into orthogonal equivalent projections $q_1,\ldots,q_k$ with same trace $1/k$. There exist partial isometries $a_\ell\in \P$ and $b_\ell\in \B_i$ such that
$$
 a_\ell^{\ast}a_\ell=p_0,\quad a_\ell a_\ell^{\ast}=p_\ell,\qquad b_\ell^{\ast}b_\ell=q_0,\quad b_\ell b_\ell^{\ast}=q_\ell.
$$
Then we have  $a_\ell^{\ast}a_m=\delta_{\ell m}p_0$ and $b_\ell^{\ast}b_m=\delta_{\ell m}q_0$. Let 
$$
 u=\sum_{\ell=1}^k b_\ell v_0a_\ell^{\ast}.
$$
Then $u$ is a unitary, since
$$
 \begin{aligned}
 u^{\ast}u&=\sum_{\ell=1}^k a_\ell v_0^{\ast}q_0v_0a_\ell^{\ast}
      =\sum_{\ell=1}^k p_\ell=1,\\
 uu^{\ast}&=\sum_{\ell=1}^k b_\ell v_0p_0v_0^{\ast}b_\ell^{\ast}
      =\sum_{\ell=1}^k q_\ell=1.
 \end{aligned}
$$
For every $x\in \P$,
$$
 uxu^{\ast}=\sum_{\ell,m=1}^k b_\ell\,v_0(a_\ell^{\ast}xa_m)v_0^{\ast}\,b_m^{\ast}.
$$
Each $a_\ell^{\ast}xa_m$ belongs to $p_0 \P p_0$, so   $v_0(a_\ell^{\ast}xa_m)v_0^{\ast}\in q_0 \B_iq_0$ and therefore  $u\P u^{\ast}\subset \B_i$.
\end{proof}

\subsection{Matching the free components}\label{sec:component-recovery}

We first extend unitary containment from the free product of two type $\mathrm{II}_1$ factors to the free product of a finite family of type $\mathrm{II}_1$ factors. Then applying the resulting statement in both directions will give the proof of our main result.

\begin{lemma}\label{cor:q50-finite-localization}
Let $\M={\ast}_{j\in J}\B_j$, where $J$ is a nonempty finite set and each  $\B_j$ is a  type  $\mathrm{II}_1$ factor. Let $\P\subset \M$ be a unital subfactor isomorphic to $\N^{{\omega}}$ for some type $\mathrm{II}_1$ factor $\N$, with $\P'\cap \M=\mathbb C1$. Then there exists a unitary $u\in\mathrm U(\M)$ and a  $j\in J$ such that $u\P u^{\ast}\subset \B_j$.
\end{lemma}

\begin{proof}
We argue by induction on the cardinality $|J|$ of $J$. If $|J|=1$, then the only component is $\M$ itself and $u=1$ works. Suppose the result holds true when the cardinality of the finite  set   is $k-1$. Now consider the case when $|J|=k$. Fix $j_0\in J$ and put $\Q={\ast}_{j\in J\setminus\{j_0\}}\B_j$. Then $|J\setminus\{j_0\}|=k-1$. We have by associativity of free products that $\M=\B_{j_0}{\ast}\Q$. Proposition~\ref{prop:q50-unitary-localization} gives $w\in\mathrm U(\M)$ such that $w\P w^{\ast}\subset \B_{j_0}$ or $w\P w^{\ast}\subset \Q$.

When  $w\P w^{\ast}\subset \B_{j_0}$, the proof is completed. When $w\P w^{\ast}\subset \Q$, $w\P w^{\ast}$ is still an ultrapower of a type $\mathrm{II}_1$ factor. Since
$$
 (w\P w^{\ast})'\cap \Q\subset (w\P w^{\ast})'\cap \M =w(\P'\cap \M)w^{\ast}=\mathbb C1,
$$
we have $ (w\P w^{\ast})'\cap \Q=\mathbb{C}1$. Thus all hypotheses of the induction statement hold for $\Q$ which has $|J|-1$ free components. Hence there exists a unitary $v\in\mathrm U(\Q)$ and $j\ne j_0$ with $vw\P w^{\ast}v^{\ast}\subset \B_j$. Let $u=vw$. Then $ u\P u^{\ast}\subset \B_j$. This completes the proof.
\end{proof}

Now we are in a position to prove our main result in this paper. With the convention ${\ast}_{\varnothing}=\mathbb C$, an isomorphism involving an empty family forces both families to be empty. It therefore suffices to consider the case when $I$ and $J$ are nonempty  in Theorem~\ref{thm:q50-main}.

\begin{proof}[Proof of Theorem~\ref{thm:q50-main}]
Set $\A_i=\Theta(\N_i^\omega)$ for each $i\in I$ and $\B_j=\M_j^\omega$ for each $j\in J$. We regard each $\A_i$ and $\B_j$   as von Neumann subalgebras of $\M$. Since $\Theta$ preserves the normalized trace, their free-product traces agree, and we may write
$$
 \M={\ast}_{i\in I}{{\A_i}}={\ast}_{j\in J}\B_j.
$$
Each $\A_i$ and $\B_j$ is an ultrapower of a type $\mathrm{II}_1$ factor and is irreducible in $\M$ by Lemma~\ref{lem:q50-no-one-sided}(1).

We first consider the case when  $I=\{i_0\}$. In this case, $\M=\A_{i_0}$ is an ultrapower of a type $\mathrm{II}_1$ factor. Apply Lemma ~\ref{cor:q50-finite-localization} to $\P=\M$ in the decomposition $\M={\ast}_{j\in J}\B_j$. It gives $u\in\mathrm U(\M)$ and $j\in J$ with $u \M u^{\ast}\subset \B_j$. Since $u\M u^{\ast}=\M$, this forces $\M=\B_j$. If $k\in J\setminus\{j\}$ existed, a Haar unitary $h\in \B_k$ would satisfy $E_{\B_j}(h)=0$ by freeness, whereas $h\in \M=\B_j$ would imply $E_{\B_j}(h)=h$, a contradiction. Hence $J$ is also a singleton. The case when $|J|=1$ can be proved similarly. Hence $I$ is a singleton $\{i_0\}$ if and only if $J$ is also a singleton $\{j_0\}$. Now we only need to take $\sigma$ to be the bijection that sends $i_0$ to $j_0$ and $u_{i_0}=1$.

Now suppose $|I|\ge 2$ and $|J|\ge2$. Apply Lemma~\ref{cor:q50-finite-localization} to each $\A_i$ using the decomposition $\M={\ast}_{j\in J}\B_j$, and to each $\B_j$ using the decomposition $\M={\ast}_{i\in I}\A_i$. The hypotheses hold because these subfactors are unital ultrapower factors with scalar relative commutants. We obtain maps $f:I\to J$, $g:J\to I$, and unitaries $u_i,v_j\in\mathrm U(\M)$ with
\begin{equation}\label{eq:mutual-containments}
 u_i{{\A_i}}u_i^{\ast}\subset \B_{f(i)},\qquad v_j\B_jv_j^{\ast}\subset \A_{g(j)}.
\end{equation}
At this point $f$ and $g$ are only maps; the next argument shows that they are inverse bijections and that the containments are equalities.

Fix $i\in I$, put $j=f(i)$, and set $w=v_ju_i$. Combining the two containments gives
$$
 w{{\A_i}}w^{\ast}\subset v_j\B_jv_j^{\ast}\subset \A_{g(f(i))}.
$$
If $g(f(i))\ne i$, this would be a unitary containment of one free component of the decomposition $\M={\ast}_{k\in I}\A_k$ in another. Lemma~\ref{lem:q50-no-one-sided}(2) rules this out, so $g(f(i))=i$. We now have $w{{\A_i}}w^{\ast}\subset {{\A_i}}$, and part~(3) of that lemma gives $w\in {{\A_i}}$ and $w{{\A_i}}w^{\ast}={{\A_i}}$. Thus
$$
 {{\A_i}}=w{{\A_i}}w^{\ast}\subset v_j\B_jv_j^{\ast}\subset {{\A_i}}
$$
and therefore  $v_j\B_jv_j^{\ast}={{\A_i}}$. Consequently,
$$
u_i\A_i u_i^{\ast}=v_j^{\ast}(w\A_iw^{\ast})v_j=v_j^{\ast}\A_i v_j=\B_j=\B_{f(i)}.
$$
This proves equality for every matched pair $i$ and $f(i)$.

For the other composition, fix $j\in J$ and put $i=g(j)$. Equation \eqref{eq:mutual-containments} gives
$$
 (u_iv_j)\B_j(u_iv_j)^{\ast} \subset u_i{{\A_i}}u_i^{\ast}\subset \B_{f(g(j))}.
$$
Applying Lemma~\ref{lem:q50-no-one-sided}(2) in the decomposition $\M={\ast}_{k\in J}\B_k$ forces $f(g(j))=j$. Hence we  have
$$
 g\circ f=\operatorname{id}_I,\qquad f\circ g=\operatorname{id}_J
$$
and  $f$ is a bijection with inverse  map $g$. Let $\sigma=f$. We have  \eqref{eq:main-conjugacy} and $|I|=|J|$.

In all cases, the matched restriction $x\mapsto u_i\Theta(x)u_i^{\ast}$ is a trace-preserving isomorphism from ${\N_i}^{{\omega}}$ onto $\M_{\sigma(i)}^{{\omega}}$. For every tracial first-order sentence $\varphi$, ultrapower transfer \eqref{eq:los} and invariance under this isomorphism give
$$
 \varphi^{{\N_i}} =\varphi^{{\N_i}^{{\omega}}} =\varphi^{\M_{\sigma(i)}^{{\omega}}} =\varphi^{\M_{\sigma(i)}}.
$$
Since these values agree for every sentence, ${\N_i}\equiv \M_{\sigma(i)}$.
\end{proof}

\begin{remark}
The matched index is unique for the given two decompositions. Indeed, if $u{{\A_i}}u^{\ast}=\B_j$ and $u'{{\A_i}}(u')^{\ast}=\B_{j'}$, then $u'u^{\ast}$ conjugates $\B_j$ onto $\B_{j'}$, so Lemma~\ref{lem:q50-no-one-sided}(2) gives $j=j'$.
\end{remark}

\medskip
\noindent\textbf{Funding.} This work is partially supported by the National Natural Science Foundation of China (12471124) and the Natural Science Foundation of Shandong Province, China (ZR2025MS93).\\

\noindent\textbf{Author contributions.} All authors performed the research and wrote the first draft of the manuscript.\\

\noindent\textbf{Data availability.} This article has no associated data.\\

\noindent\textbf{Competing interests.} The authors declare that they have no conflict of interest.\\

\noindent\textbf{Declaration of AI Assistance.} The authors used ChatGPT (OpenAI) to discuss and develop mathematical arguments and improve the writing. We carefully reviewed every suggestion given by AI and independently checked the mathematical content. The authors take full responsibility for the final manuscript.

\end{document}